\documentclass[12pt]{amsart}
\usepackage[bib,julia]{ulthiel}
\usepackage{booktabs}
\usepackage{tabularx}
\usepackage{needspace}
\usepackage{placeins}
\usepackage[margin=3cm]{geometry}
\usetikzlibrary{arrows.meta}
\hypersetup{hidelinks,pdftitle={A Lean formalization of the classification of symplectic reflection groups},
  pdfauthor={Ulrich Thiel}}

\lstdefinelanguage{Lean}{
  morekeywords={structure,where,def,theorem,Prop,Type,fun},
  morecomment=[l]{--},
  sensitive=true
}
\lstdefinestyle{lean}{
  language=Lean,
  basicstyle=\ttfamily\scriptsize,
  keywordstyle=\bfseries,
  commentstyle=\color{juliacomment},
  showstringspaces=false,
  breaklines=false,
  keepspaces=true,
  columns=fullflexible,
  aboveskip=6pt plus 2pt,
  belowskip=6pt plus 2pt,
  inputencoding=utf8,
  extendedchars=true,
  literate=
    {ℂ}{{$\mathbb{C}$}}1
    {⟪}{{$\langle\!\langle$}}2
    {⟫}{{$\rangle\!\rangle$}}2
    {→}{{$\to$}}2
    {⋆}{{$^\star$}}1
    {ₗ}{{$_l$}}1
    {ᵢ}{{$_i$}}1
    {≃}{{$\simeq$}}1
    {∀}{{$\forall$}}1
    {∃}{{$\exists$}}1
    {∧}{{$\wedge$}}1
    {∨}{{$\vee$}}1
    {∈}{{$\in$}}1
    {≤}{{$\le$}}1
    {⊥}{{$\bot$}}1
    {⊤}{{$\top$}}1
    {τ}{{$\tau$}}1
    {↔}{{$\leftrightarrow$}}2
}

\newcommand{\HH}{\mathbb H}

\title[A Lean formalization of symplectic reflection groups]{A Lean formalization of the classification of symplectic reflection groups}
\author[U. Thiel]{Ulrich Thiel}
\address{Department of Mathematics, University of Kaiserslautern--Landau (RPTU), Postfach 3049, 67663 Kaiserslautern, Germany}
\email{ulrich.thiel@rptu.de}
\date{15 December 2026}

\begin{document}
\begin{abstract}
Cohen's classification of the finite quaternionic reflection groups from 1980 is also the
classification of the finite symplectic reflection groups. It is used in the study of the
symplectic reflection algebras of Etingof and Ginzburg and of symplectic quotient singularities
and their resolutions, and since about 2020 also in supersymmetric field theories and M-theory.
Yamagishi, Waldron and Taylor have shown that the list contains errors: complex groups
listed among the proper ones, groups listed twice, and missing groups. I report on a complete
formalization of the classification in the proof assistant Lean. It proves, for a corrected list,
that the listed groups are irreducible quaternionic
reflection groups, that every such group is conjugate to one of them, and that different entries
are not conjugate. For the groups that stay primitive after complexification, where Cohen relies
on long case analyses of Huffman, Wales and Blichfeldt, the formal proof follows the route of
Lehrer and Taylor for the Shephard--Todd classification, carried over to the quaternions. Beyond
the problems found by Yamagishi, Waldron and Taylor, the formalization found gaps in proofs of
true statements and misprints, but no further missing or superfluous group. We
provide explicit matrix models of all groups in the Julia package ReflectionGroups.jl, based on the
open source computer algebra system OSCAR. Obviously,
all the work was done by AI.
\end{abstract}
\maketitle

\section{Introduction}

A reflection of a Euclidean space is an orthogonal map whose fixed space is a hyperplane, and the
finite groups generated by reflections are the finite Coxeter groups. Shephard and Todd classified
the finite groups generated by unitary reflections of $\CC^n$ \cite{shephard1954finite}. The next
step is the quaternions. Let $V=\HH^n$, as a left $\HH$-module, with its standard quaternionic
hermitian form. A
\emph{quaternionic reflection} is a unitary $\HH$-linear map of finite order whose fixed space is a
quaternionic hyperplane, and a \emph{quaternionic reflection group} is a finite group
generated by such maps. Cohen classified the irreducible ones in 1980 \cite{cohen1980finite}.

The smallest examples have rank one. The unitary $\HH$-linear maps of $\HH$ are the right
multiplications $x\mapsto xq$ by unit quaternions $q$, and the hyperplane of $\HH$ is $0$. So every
finite group of unit quaternions is a quaternionic reflection group of rank one: the cyclic groups,
the binary dihedral groups, and the binary tetrahedral, octahedral and icosahedral groups $T$, $O$,
$I$ of orders $24$, $48$ and $120$. The
complete list consists of six families: monomial groups built from pairs of quaternion groups, three
families of rank two, the complex reflection groups regarded over $\HH$, and thirteen exceptional
groups of ranks two to five (Table~\ref{tab:families}).\enlargethispage{3pt}

\begin{figure}[tbp]
\centering
\includegraphics[width=\textwidth]{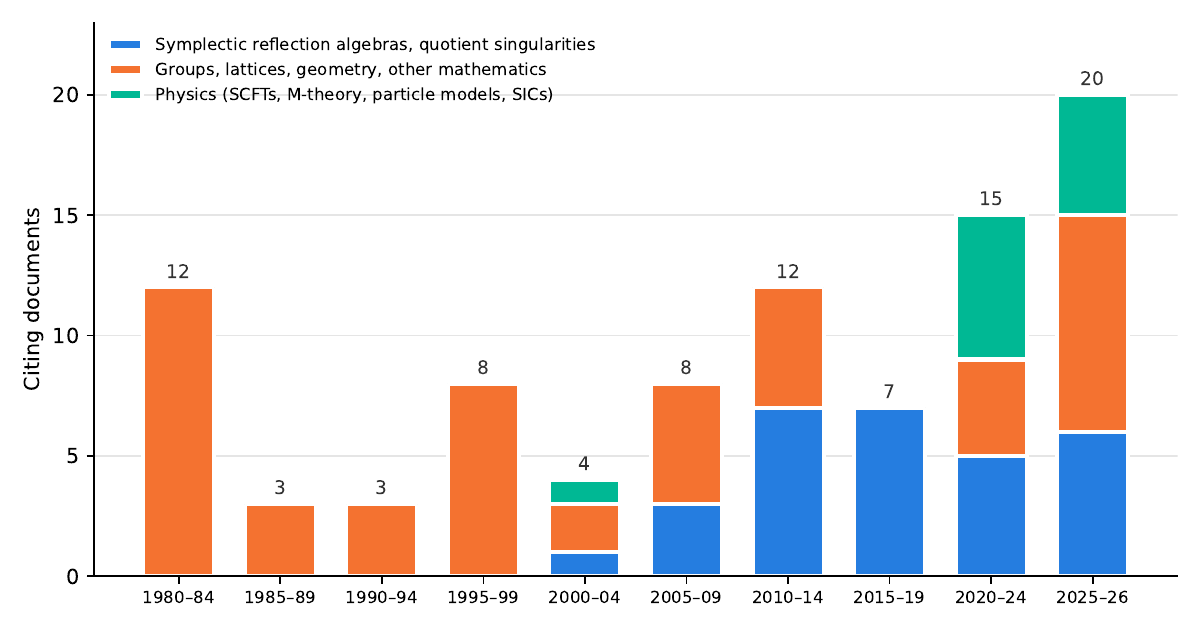}
\caption{Documents citing \cite{cohen1980finite} in Google Scholar, grouped by topic.}
\label{fig:citations}
\end{figure}

Writing $\HH^n=\CC^{2n}$, a quaternionic reflection fixes a complex subspace of codimension two
and preserves a complex symplectic form. It is a \emph{symplectic reflection} in the sense of
Etingof and Ginzburg \cite{etingof2002symplectic}, and every finite group generated by symplectic
reflections of a complex symplectic space becomes a quaternionic reflection group in a suitable
basis \cite[Proposition~1.4]{cohen1980finite}. Cohen's list is therefore also the list of the
finite symplectic reflection groups. Until about 2000 the papers citing it come from finite group
theory and lattices (Figure~\ref{fig:citations}). In the first years the
groups and their lattices served the study of sporadic simple groups: Tits related the Hall--Janko
group to a quaternionic form of the Leech lattice \cite{tits1980quaternions}, and Wilson later
described its double cover $2.J_2$ as a quaternionic reflection group \cite{wilson1986geometry}. In 2002
Etingof and Ginzburg introduced symplectic reflection algebras and their Calogero--Moser spaces
\cite{etingof2002symplectic}. With them, and with the study of symplectic quotient singularities
and their resolutions, a new field of research arose that uses Cohen's list; two of my own papers
with Bellamy and Schmitt rest on it \cite{bellamy2022towards,bellamy2023parabolic}. Since about 2020 the
list is also used in physics, in supersymmetric field theories and M-theory. The years 2025 and
2026 alone have more citing documents than any earlier five-year period.

In 2018 Yamagishi remarked that
Cohen's list ``includes some improper groups and mutually conjugate groups''
\cite[\S6]{yamagishi2018smoothness}; an improper group is a complex reflection group regarded over
$\HH$, so it belongs to the Shephard--Todd list. In 2025 Waldron
\cite{waldron2025elementary} and Taylor \cite{taylor2025systems} reworked the imprimitive groups of
rank two and found groups missing from Cohen's Table~I, and Taylor \cite{taylor2025systems} found
three groups that Cohen calls primitive to be imprimitive (see also
\cite{waldron2026imprimitive}). The classification is long and hard, and most of Cohen's list is
right; the problems sit mostly where Cohen left out details: the proof of his Lemma~2.3 is
omitted, and the verification behind Theorem~4.2 is described as ``a simple but sometimes tedious
task'' \cite[p.~317]{cohen1980finite}. So the whole list had to be checked again. For the groups that stay
primitive after complexification, Cohen relies on the classifications of Huffman, Wales and
Blichfeldt \cite{huffman1975linear,huffman1977linear,wales1978linear,blichfeldt1917finite}, long
case analyses which, as far as I know, have not been reworked since. I had long hoped that someone
would go through the classification carefully, but I would not have attempted it by hand. Strong AI
models have changed this: with them, a complete formal proof of the classification came within
reach, and I took up the problem.

This report presents the result, a complete formalization of the classification in the proof
assistant Lean~4 with its mathematical library Mathlib \cite{moura2021lean,mathlib2020}, driven by the AI
Claude Code (claude-opus-5-5). Its main
theorem, Theorem~\ref{thm:main}, gives a corrected list and proves that it contains every
irreducible finite quaternionic reflection group exactly once up to conjugacy. We also
wrote a human-readable account of the formal proof as a book of $76$ pages \cite{thiel2026book}, and we provide
all groups of the list as explicit matrix groups in the Julia package ReflectionGroups.jl
\cite{thiel2026reflectiongroups}, based on the open source computer algebra system OSCAR
\cite{OSCAR,OSCAR-book} (Sections~\ref{sec:lean} and~\ref{sec:julia}). The manual
\cite{thiel2026manual} is the entry point to the formalization: it states the main theorem and the
corrections to the literature in detail, sketches the proofs and names the Lean declarations. Obviously, all the
work was done by AI: the formalization, the book, the package and this report were written by
Claude Code in dialogue with me.

\subsection*{Acknowledgements}
This work is a contribution to the SFB-TRR 195 ``Symbolic Tools in Mathematics
and their Application'' of the German Research Foundation (DFG), Project-ID
286237555.

\FloatBarrier
\section{The classification theorem}\label{sec:theorem}

\begin{figure}[b]
\centering
\begin{tikzpicture}[
  box/.style={draw,rounded corners=3pt,align=center,font=\small,inner sep=4pt,
    minimum height=2.6em,text width=#1},
  box/.default=5.4em,
  arr/.style={-{Stealth[length=5pt]},thin},
  fam/.style={font=\footnotesize\itshape,align=center}]
\node[box=13em] (G) at (-1.4,0) {symplectically irreducible\\ symplectic reflection group};
\node[box] (C) at (-4.4,-1.7) {Complex};
\node[box] (P) at (1.6,-1.7) {Proper};
\node[box] (R1) at (-2.6,-3.4) {Rank 1};
\node[box] (Im) at (0.2,-3.4) {Imprimitive};
\node[box] (Pr) at (5.8,-3.4) {Primitive};
\node[box] (R3) at (-1.2,-5.4) {Rank $n\ge3$};
\node[box] (R2) at (1.6,-5.4) {Rank 2};
\node[box] (IC) at (4.4,-5.4) {Imprimitive\\ over $\CC$};
\node[box] (PC) at (7.2,-5.4) {Primitive\\ over $\CC$};
\draw[arr] (G) -- (C); \draw[arr] (G) -- (P);
\draw[arr] (P) -- (R1); \draw[arr] (P) -- (Im); \draw[arr] (P) -- (Pr);
\draw[arr] (Im) -- (R3); \draw[arr] (Im) -- (R2);
\draw[arr] (Pr) -- (IC); \draw[arr] (Pr) -- (PC);
\node[fam,below=2pt of C] {families 1 ($K$ cyclic), 5};
\node[fam,below=2pt of R1] {family 1};
\node[fam,below=2pt of R3] {family 1};
\node[fam,below=2pt of R2] {families 1, 2, 3};
\node[fam,below=2pt of IC] {family 4};
\node[fam,below=2pt of PC] {family 6};
\end{tikzpicture}
\caption{Cohen's case distinction, and where the families of Table~\ref{tab:families} arise.}
\label{fig:proof}
\end{figure}
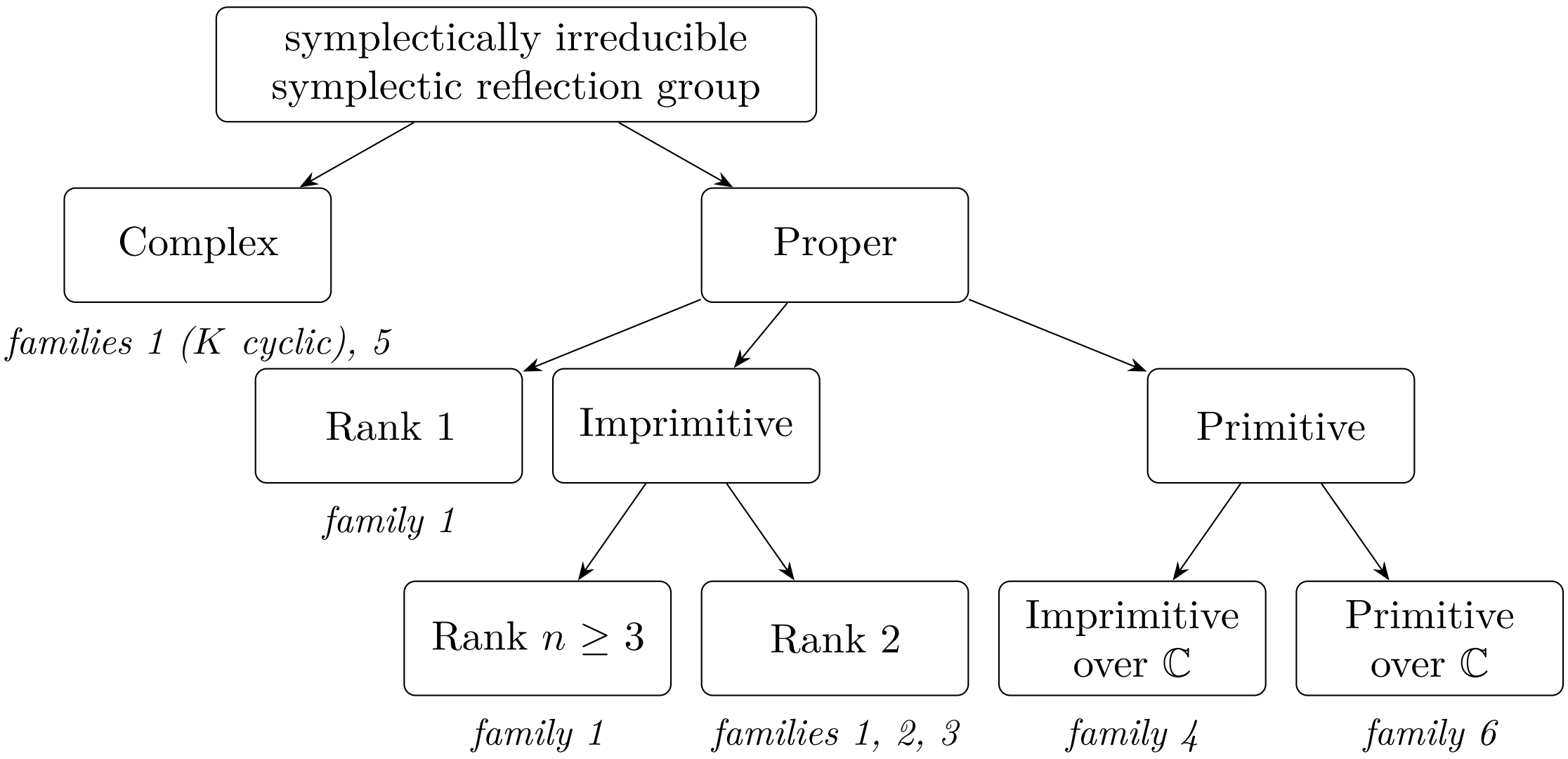

Instead of $\HH^n$, the formalization works with a finite-dimensional complex vector space $V\ne0$ with
a positive definite hermitian form and a \emph{quaternionic structure}: a conjugate-linear map
$J\colon V\to V$ with $J^2=-1$ and $\langle Jx,Jy\rangle=\langle y,x\rangle$. The quaternion
$z+wj$ acts as $z+wJ$, so $V$ is a left $\HH$-module of rank $n=\frac12\dim_\CC V$, and the
$\HH$-linear maps are the complex linear maps commuting with $J$. Cohen uses right $\HH$-modules;
quaternion conjugation of coordinates translates between the two. A \emph{symplectic reflection} is
a unitary map $g$ of finite order commuting with $J$ such that $1-g$ has rank two \cite[Definition~1.2]{etingof2002symplectic}.
A \emph{symplectic reflection group} is a finite group of unitary maps commuting with $J$ that is
generated by symplectic reflections; it is \emph{symplectically irreducible} if $0$ and $V$ are its
only invariant $J$-stable subspaces, \emph{complex} if $V=W\oplus JW$ for an invariant complex
subspace $W$, and \emph{proper} otherwise. A \emph{system of imprimitivity} of a group $G$ of linear maps of $V$ is a decomposition $V=V_1\oplus\dots\oplus V_k$,
$k\ge2$, into nonzero subspaces that $G$ permutes. An irreducible group is \emph{imprimitive} if it
has a system of imprimitivity of $J$-stable subspaces, and \emph{primitive} otherwise; it is
\emph{primitive over $\CC$} if it has no system of imprimitivity at all. Every symplectic
reflection group is a product of irreducible ones on orthogonal
$J$-stable subspaces, so it suffices to classify these. Cohen's proof divides them by the
properties just defined (Figure~\ref{fig:proof}).

\begin{table}[b]
\centering\small
\renewcommand{\arraystretch}{1.25}
\begin{tabularx}{\textwidth}{@{}l>{\raggedright\arraybackslash}Xll@{}}
\toprule
Family & Parameters and conditions & Rank & Box in Fig.~\ref{fig:proof}\\
\midrule
1.\ $G_n(K,H)$ & $K=C_m$, $H=C_{m/p}$ with $p\mid m$ & $n$ & Complex\\
 & $K$ not cyclic, $n=1$, $H=K$ & $1$ & Rank 1\\
 & $K$ not cyclic, $n=2$ & $2$ & Rank 2\\
 & $K$ not cyclic, $n\ge3$ & $n$ & Rank $n\ge3$\\
2.\ $G_m(a,b,r)$ & $m\ge2$, $1\le a\le b$, $a,b\mid m$, $\gcd(a,b)=1$, $(a,b)\ne(1,1)$;
  $r=2ab$, or $r=ab$ with $ab$ odd; $(b,r)\ne(m,2m)$, $(a,m,r)\ne(2,2b,2m)$ & $2$ & Rank 2\\
3.\ sporadic & $G(T,C_2,c_{o_0})$, $G(O,C_2,1)$, $G(O,D_2,1)$, $G(I,C_1,\alpha_I)$,
  $G(I,C_2,1)$, $G(I,C_2,\alpha_I)$ & $2$ & Rank 2\\
4.\ $E(H)$ & $d\ge1$; $A_4$: $3\mid d$; $S_4$, $\chi=1$: $2\mid d$; $S_4$, $\chi\ne1$: $4\nmid d$; $A_5$: $2$,
  $3$ or $5\mid d$; always $d\ne1$, and $d\ne2$ if $\chi=1$ & $2$ & Imprimitive over $\CC$\\
5.\ $H_\HH$ & $H$ primitive complex reflection group on $W$: $G_4,\dots,G_{37}$, or
  $W(A_n)\cong S_{n+1}$ with $n\ge4$ & that of $H$ & Complex\\
6.\ Table II & $W(\mathcal O_1)$, $W(\mathcal O_2)$, $O_3$, $P_1$, $P_2$, $P_3$; $Q$, $R$; $S_1$,
  $S_2$, $S_3$, $T$; $U$ & $2$; $3$; $4$; $5$ & Primitive over $\CC$\\
\bottomrule
\end{tabularx}
\caption{The types of irreducible quaternionic reflection groups. In family~1 the pair $(K,H)$ is
one of $(C_m,C_{m/p})$; $(D_m,C_m)$, $(D_m,C_{2m})$ with $m\ne2$, $(D_m,D_{m/2})$ with $m$ even,
$(D_m,D_m)$, where $m\ge2$; $(T,D_2)$, $(T,T)$, $(O,T)$, $(O,O)$, $(I,I)$. Moreover $H=K$ if
$n=1$, $K\ne C_1$ if $n\ge2$, and $(K,H)\ne(C_2,C_1),(C_4,C_1)$ if $n=2$.}
\label{tab:families}
\end{table}

The list in Table~\ref{tab:families} consists of \emph{types}: symbols with parameters, such as
$G_n(K,H)$. A type defines a group with respect to a \emph{quaternionic frame}, a family
$e_1,\dots,e_n$ such that the $e_i$ and $Je_i$ form an orthonormal basis of $V$. The unitary maps
commuting with $J$ act transitively on these frames, so a type determines a conjugacy class of
groups under these maps. Theorem~\ref{thm:main} says that this is a bijection between the types and
the conjugacy classes of symplectically irreducible symplectic reflection groups.

Several types have finite groups of unit quaternions as parameters. Let $C_m$ be the $m$-th roots
of unity in $\CC$,
$D_m=\langle C_{2m},k\rangle$ of order $4m$, $T=\langle D_2,\frac12(-1+i+j+k)\rangle$,
$O=\langle T,\frac1{\sqrt2}(i-1)\rangle$ and $I=\langle D_2,\frac12(\rho+\sigma i-j)\rangle$ with
$\rho=\frac12(1+\sqrt5)$ and $\sigma=1-\rho$.

\needspace{5\baselineskip}
The types of Table~\ref{tab:families} define the following groups.
\begin{itemize}
\item For finite groups $[K,K]\le H\le K$ of unit quaternions, $G_n(K,H)$ consists of the maps
  $e_i\mapsto d_ie_{\pi(i)}$ with a permutation $\pi$, $d_i\in K$ and $d_1\cdots d_n\in H$
  \cite[\S2.8]{cohen1980finite}.
\item For a group $A$ of pairs of unit quaternions that is closed under exchanging the entries,
  $G(A)$ consists of the maps $\operatorname{diag}(x,y)$ and $e_1\mapsto ye_2$, $e_2\mapsto xe_1$
  with $(x,y)\in A$. Cohen's $G(K,H,\alpha)$ is $G(A)$ for the pairs with $yH=\alpha(xH)$, where
  $H\trianglelefteq K$ and $\alpha$ is an involutive automorphism of $K/H$
  \cite[\S2.1]{cohen1980finite}. Let $o_0=\frac1{\sqrt2}(i+j)$, $c_{o_0}$ the conjugation by $o_0$, and
  $\alpha_I$ the automorphism of $I$ induced by $\sqrt5\mapsto-\sqrt5$ and $(i,j,k)\mapsto(-i,k,j)$.
\item For $m\ge2$ and $\omega=e^{\pi i/m}$, Waldron's group $G_m(a,b,r)$ is $G(A)$ for the group $A$
  generated by the pairs $(x,x^{-1})$ with $x=\omega^a,k,\omega^bk$ and by $(\omega^r,1)$,
  $(1,\omega^r)$ \cite[(5.35)]{waldron2025elementary}. Here $r$ is the exponent of the generator of
  $H=\langle\omega^r\rangle$; Waldron writes $j$ for $k$ and uses the order of $H$ as last index.
\item Let $W$ be a Lagrangian plane ($JW=W^\perp$) with orthonormal basis $u_1,u_2$, and $s$ the map
  commuting with $J$ with $su_1=Ju_2$ and $su_2=-Ju_1$. A unitary map $u$ of $W$ extends uniquely to
  an $\HH$-linear unitary map $u_\HH$ of $V$; for a group $H$ on $W$ let
  $H_\HH=\{u_\HH : u\in H\}$ and $E(H)=\langle s,H_\HH\rangle$. Let $M$ be generated by the scalars
  and a primitive reflection group of type $A_4$, $S_4$ or $A_5$ on $W$, let $\chi$ be trivial or,
  for $S_4$, the sign of the permutation of the six vertex lines of the octahedron, and let
  $H=\{x\in M:\det(x)^d=\chi(x)\}$ with $d\ge1$. In Cohen's notation \cite[Lemma~3.3]{cohen1980finite},
  $H$ is $\mu_{2d}T$, $\mu_{2d}O$, $\mu_{2d}I$ or $(\mu_{4d}\mid\mu_{2d};O\mid T)$.
\item The thirteen groups of \cite[Table~II]{cohen1980finite} are generated by the reflections in
  the lines of a root system printed there, with the corrections of Section~\ref{sec:errors}.
\end{itemize}
A group \emph{has type} $\tau$ if it is the group of $\tau$ in Table~\ref{tab:families} with
respect to some quaternionic frame (for $E(H)$, some Lagrangian plane with orthonormal basis).

\needspace{9\baselineskip}
\begin{theorem}[Cohen, corrected]\label{thm:main}
\leavevmode
\begin{enumerate}
\item Every group of a type in Table~\ref{tab:families} is a symplectically irreducible symplectic
  reflection group.
\item Every symplectically irreducible symplectic reflection group has exactly one type.
\item Two groups with types are conjugate by a unitary map commuting with $J$ if and only if their
  types are equal.
\end{enumerate}
\end{theorem}

Cohen claims part~(3) for his Table~I \cite[Theorem~2.6]{cohen1980finite}, where it is false
(Section~\ref{sec:errors}), and for $n\ge3$ the uniqueness of $K$
\cite[Theorem~2.9]{cohen1980finite}; for the other groups he does not address part~(3). Every type has a model on $\CC^{2n}$ with the standard quaternionic structure, generated by
explicit unitary symplectic matrices; Section~\ref{sec:julia} explains how to compute with them.

\FloatBarrier
\section{The groups primitive over $\CC$}\label{sec:primitive}

The hardest case is that of the groups which stay primitive over $\CC$, the rightmost box of
Figure~\ref{fig:proof}. Cohen reads the groups off the classifications
of finite primitive linear groups generated by elements fixing a subspace of codimension two, by
Huffman and Wales \cite{huffman1975linear,huffman1977linear,wales1978linear}, and in rank two off
Blichfeldt's list of the finite subgroups of $\mathrm{PGL}_4(\CC)$ \cite{blichfeldt1917finite}.
These lists rest on further classification results, and formalizing them is out of reach.

The Shephard--Todd classification faces the same problem: the original proof also reads the
primitive groups off Blichfeldt's lists. Lehrer and Taylor give a different proof
\cite[Chapters~7--8]{lehrer2009unitary}. Blichfeldt's theorem bounds the order of a reflection;
the trace of a product of two reflections restricts the angle between their roots; the root lines
then form line systems with few angles, which can be classified; and suitable integral
realizations of these systems give existence and finiteness of the groups. To prepare this project, I
first had the Shephard--Todd classification formalized along this route, because Lehrer and
Taylor's book gives a complete and careful basis for it. The same chain of ideas then turned out to
work over the quaternions:
\begin{itemize}
\item The order of a reflection is bounded as in the complex case, and an analysis of pairs of
  reflections shows that all reflections have order two when $n\ge3$; in rank two, reflections of
  order three and four also occur.
\item The angles between roots of reflections of order two take only a few values, and the root
  lines form quaternionic line systems, which are classified. This gives the root systems $Q$, $R$,
  $S_1$, $S_2$, $S_3$, $T$, $U$ of ranks three to five, and suitable integral realizations show
  that their reflections generate finite groups.
\end{itemize}
In rank two, the quaternionic lines of $\HH^2$ form a sphere $S^4\subset\RR^5$, on which
$\mathrm{Sp}(2)$ acts through the double cover $\mathrm{Sp}(2)\to\mathrm{SO}(5)$, and a reflection
of order two acts as minus a reflection of $\RR^5$. So the reflections of order two of a group give
a real line system in $\RR^5$, and the proof obtains $O_3$, $P_1$, $P_2$ and $P_3$ from the
classification of real line systems in the Shephard--Todd formalization. The groups without reflections of order two
are $W(\mathcal O_1)$ and $W(\mathcal O_2)$. The details are in \cite[Chapter~9]{thiel2026book}.

Numerical
experiments in Python, Sage and Julia helped to find configurations, frames and identities; all of
them were then proved in Lean. The thirteen groups are defined by explicit models, and in suitable
frames the reflections in the root lines of Cohen's Table~II generate them; this is how Table~II
was checked. The data of Table~II were read from a scan of the paper; every misprint reported in
Section~\ref{sec:errors} was checked against the printed paper.

\FloatBarrier
\section{Corrections to Cohen's paper}\label{sec:errors}

Table~\ref{tab:errors} lists the problems in \cite{cohen1980finite}, with the work that first
pointed them out, as far as I know. Yamagishi's type $(G)_{l,1}$ \cite[pp.~628, 631]{yamagishi2018smoothness}
is Cohen's $G(D_m,1,\beta_1)$, and his type $(Q)$, which he shows to be conjugate to type $(J)$, is
Cohen's $G(O,1,\varepsilon)$. Here $\beta_1$ is the automorphism of $D_m$ that fixes $C_{2m}$ and maps $k$
to $-k$, and $\varepsilon$ is the automorphism of $O$ that fixes $T$ and maps $(1+i)/\sqrt2$ to its
negative. In Table~II the last family of root lines of $\mathcal O_1$ must be
$(-\delta^2j/\sqrt2,\gamma^l)(1-k)$ instead of $(\delta j/\sqrt2,\gamma^l)(1-k)$, and the second
family of $O_3$ must contain $\gamma^m j\sqrt2$ instead of $\gamma j\sqrt2$, where
$\gamma=(-1+i\sqrt3)/2$ and $\delta=(-1+j\sqrt3)/2$. The full statements, with the corrected versions and their proofs or
counterexamples, are in the manual \cite{thiel2026manual}.

\begin{table}[tbp]
\centering\small
\renewcommand{\arraystretch}{1.2}
\begin{tabularx}{\textwidth}{@{}l>{\raggedright\arraybackslash}Xl@{}}
\toprule
Place in \cite{cohen1980finite} & Problem & First noted\\
\midrule
Table I & $G(D_m,1,\beta_1)$ is complex & \cite{yamagishi2018smoothness}\\
Table I & $G(O,1,\varepsilon)$ and $G(T,C_2,c_{o_0})$ are conjugate & \cite{yamagishi2018smoothness}\\
Table I & three groups with $H=1$ and $K=T,O,I$ are complex: $G_{12}$, $G_{13}$, $G_{22}$ &
  \cite[Theorem~7.3]{taylor2025systems}\\
Table I & the groups $G_m(a,b,ab)$ with $ab$ odd and $1<ab<m$ are missing &
  \cite{waldron2025elementary}, \cite{taylor2025systems}\\
Lemma 2.3 & false: conjugate groups need not have conjugate $K$ (true if $H\not\subseteq\{\pm1\}$) &
  \cite{waldron2025elementary}\\
Lemma 3.2 & $E(H)$ is imprimitive for $H=G_{12},G_{13},G_{22}$ & \cite[Theorem~7.9]{taylor2025systems}\\
Theorem 2.9 & gap in the proof that $K$ is unique (fails for $\lvert H\rvert$ odd); statement true &
  this work\\
Theorem 2.9 & gap in the existence proof (the subgroup $G_1$ can be reducible, e.g.\ for
  $G_n(C_2,C_1)$); statement true & this work\\
Theorem 3.6 & gap in the proof (a reflection with a required action on lines is not justified);
  statement true & this work\\
Table I & $\lvert G(I,I,1)\rvert=28800$, not $14400$ & \cite{waldron2025elementary}\\
Table I & $\lvert L_1\rvert=20$ for $G(O,C_2,1)$, not $14$ & \cite{waldron2025elementary}\\
\S\S2.6--2.9 & misprints: $G(O,1,1)$ for $G(O,C_2,1)$, $G(m,r,n)$ for $G(mr,r,n)$, ``$D(K)\le H$
  is abelian'' for ``$K/H$ is abelian'' & this work\\
Table II & misprinted root lines for $\mathcal O_1$ and $O_3$; $T$ has rank $4$, not $5$ & this work\\
\bottomrule
\end{tabularx}
\caption{Problems in \cite{cohen1980finite}. ``This work'' means found during the formalization.}
\label{tab:errors}
\end{table}

Every missing, superfluous or doubly listed group that the formalization exposed had been pointed
out before by Yamagishi, Waldron or Taylor; the formalization added gaps in proofs of true
statements, and misprints. Waldron shows that $G_n(1,n,n)$ and $G_{2n}(2,n,4n)$ are isomorphic for
odd $n$ \cite[Theorem~5.3]{waldron2025elementary}; they are even conjugate
\cite[Theorem~7.7]{taylor2025systems}, so only one of them is in the list. Taylor revises the same part of Cohen's Table~I in Cohen's notation $G(K,H,\varphi)$
\cite[Table~5]{taylor2025systems}; the manual \cite{thiel2026manual} compares his table with
Table~\ref{tab:families}. The formalization uses Waldron's parametrization of the case $K=D_m$
because it comes with explicit generators.

\begin{remark}
My papers \cite{bellamy2022towards,bellamy2023parabolic} with Bellamy and Schmitt rest on Cohen's
list, and their theorems remain correct. In particular, the main theorem of
\cite{bellamy2023parabolic}, that every parabolic subgroup of a symplectic reflection group is a
symplectic reflection group, holds without restriction. For \cite{bellamy2022towards} two changes of
the list matter. First, the classification of projective symplectic resolutions there uses that among imprimitive
groups only the wreath products $K\wr S_n$ and one group of order $32$ give a projective
symplectic resolution \cite[Theorem~1.2]{bellamy2016nonexistence},
\cite[Theorem~6.1]{yamagishi2018smoothness}, as recalled in \cite[\S1]{bellamy2022towards}. The
proof of Bellamy and Schedler goes through Cohen's Table~I case by case, so it does not cover the
missing groups $G_m(a,b,ab)$, but their argument for $K=D_m$ \cite[\S6.4]{bellamy2016nonexistence}
applies to them. Here $H=C_\ell$ with $\ell=2m/(ab)\ge4$, since $ab$ is a proper divisor of $m$, so
the two end components of the exceptional fibre of the minimal resolution of $\CC^2/C_\ell$ are
disjoint. The rotations in $D_m/C_\ell$ form a characteristic subgroup $P\cong C_{ab}$, so
$\alpha(P)=P$. It maps every component to itself, while the other elements of $D_m/C_\ell$
interchange the two end components. A nontrivial symplectic automorphism of finite order of a
smooth surface fixes no curve pointwise, so $P$ has exactly two fixed points on an end component;
their stabilizer is exactly $P$, they are isolated, and they lie in different orbits. By the
criterion \cite[Theorem~5.4]{bellamy2016nonexistence}, these groups give no projective symplectic
resolution.
Second, Taylor's result settles three open cases. Among the $39$ groups $E(H)$ of
\cite[Table~6]{bellamy2022towards}, for which it is open whether $V/E(H)$ admits a projective symplectic resolution, are the
three groups of Cohen's Lemma~3.2, which Cohen calls primitive. They are imprimitive and
conjugate to groups $G(K,C_2,\alpha)$ \cite[Theorems~7.1 and~7.9]{taylor2025systems}. In rank two, $K\wr S_2$ has order $2|K|^2$, while the three
groups have orders $96$, $192$ and $480$, so none of them gives a projective symplectic resolution. This leaves $36$ open
cases instead of $39$ in \cite{bellamy2022towards}, and $42$ instead of $45$ in
\cite[Remark~6.2]{bellamy2023parabolic}.
\end{remark}

\FloatBarrier
\section{The formalization}\label{sec:lean}

The Lean proof is in the directory \texttt{Ulthiel/SymplecticReflectionGroup/Classification} of the repository
\texttt{lean-formalizations} \cite{thiel2026lean}, and Theorem~\ref{thm:main} is
\texttt{SymplecticReflectionGroup.cohen\_compact}. By \texttt{\#print axioms}, it uses only the
standard axioms \texttt{propext}, \texttt{Classical.choice} and \texttt{Quot.sound}, so the proof
contains no \texttt{sorry} and no \texttt{native\_decide}. The manual \cite{thiel2026manual} is
the entry point to the code: it names the Lean declarations of the main theorem, of the steps of
the proof and of the corrections.

The Lean statement of Theorem~\ref{thm:main} uses the following definitions (docstrings omitted; \texttt{linMap g} is the linear map underlying a unitary map $g$):
\begin{lstlisting}[style=lean]
structure QuaternionicStructure (V : Type*) [NormedAddCommGroup V] [InnerProductSpace ℂ V] where
  toLinearMap : V →ₗ⋆[ℂ] V
  inner_map_map' : ∀ x y, ⟪toLinearMap x, toLinearMap y⟫_ℂ = ⟪y, x⟫_ℂ
  map_map' : ∀ x, toLinearMap (toLinearMap x) = -x

def IsSymplecticReflection (g : End ℂ V) : Prop :=
  IsOfFinOrder g ∧ finrank ℂ (LinearMap.range (1 - g)) = 2

def IsSymplecticReflectionGroup (J : QuaternionicStructure V) (G : Subgroup (V ≃ₗᵢ[ℂ] V)) :
    Prop :=
  Finite G ∧ (∀ g ∈ G, ∀ x, J (g x) = g (J x)) ∧
    Subgroup.closure {g | g ∈ G ∧ IsSymplecticReflection (linMap g)} = G

def IsSymplecticallyIrreducible (S : Set (End ℂ V)) : Prop :=
  ∀ E : Submodule ℂ V, J.IsStable E → (∀ g ∈ S, E.map g ≤ E) → E = ⊥ ∨ E = ⊤
\end{lstlisting}
\needspace{13\baselineskip}
Theorem~\ref{thm:main} is the following statement, for a quaternionic structure \texttt{J} on
\texttt{V}:
\begin{lstlisting}[style=lean]
theorem cohen_compact [FiniteDimensional ℂ V] [Nontrivial V] :
    (∀ (G : Subgroup (V ≃ₗᵢ[ℂ] V)) (τ : QRType), τ.Valid → IsQRTypeOf J G τ →
      IsSymplecticReflectionGroup J G ∧
        IsSymplecticallyIrreducible J (linMaps (G : Set (V ≃ₗᵢ[ℂ] V)))) ∧
    (∀ G : Subgroup (V ≃ₗᵢ[ℂ] V), IsSymplecticReflectionGroup J G →
      IsSymplecticallyIrreducible J (linMaps (G : Set (V ≃ₗᵢ[ℂ] V))) →
      ∃! τ : QRType, τ.Valid ∧ IsQRTypeOf J G τ) ∧
    (∀ (G G' : Subgroup (V ≃ₗᵢ[ℂ] V)) (τ τ' : QRType), τ.Valid → τ'.Valid →
      IsQRTypeOf J G τ → IsQRTypeOf J G' τ' →
      ((∃ w : V ≃ₗᵢ[ℂ] V, (∀ x, J (w x) = w (J x)) ∧ G.map (MulAut.conj w).toMonoidHom = G') ↔
        τ = τ'))
\end{lstlisting}
Here \texttt{QRType} is the list of Table~\ref{tab:families}, \texttt{$\tau$.Valid} the conditions on
the parameters, and \texttt{IsQRTypeOf J G $\tau$} says that \texttt{G} is the group of type $\tau$
in some frame. Every type has a model: by
\texttt{QRType.model\_spec}, the model of $\tau$ on $\CC^{2n}$ is a symplectically irreducible
symplectic reflection group of type $\tau$. Together, the two theorems rule out superfluous
entries: an entry that does not give an irreducible reflection group contradicts
\texttt{model\_spec}, and an entry listed twice contradicts the third part of
Theorem~\ref{thm:main}. So Lean contains a classification whose correctness rests only on the
definitions above: whatever \texttt{QRType} contains, the two theorems make it a complete list
without repetitions, and comparing \texttt{QRType} with Table~\ref{tab:families} checks only that
Table~\ref{tab:families} describes this list.

Table~\ref{tab:size} gives the size of the parts of the proof. Shared linear algebra and the
Shephard--Todd classification are not counted. The latter enters through the complex groups
(family~5), the group $M$ of the groups $E(H)$ and the real line systems in rank two, and adds about
$42{,}000$ lines in $42$ files.
The AI worked on the formalization of Cohen's classification for about $86$ hours, in about $8{,}800$ model calls with about $15$ million output tokens.

\begin{table}[!h]
\centering\small
\begin{tabular}{@{}lrr@{}}
\toprule
Part & Files & Lines\\
\midrule
Basics, reductions, rank one, finite groups of unit quaternions & 14 & 7{,}900\\
Imprimitive groups & 9 & 10{,}200\\
Groups $E(H)$ & 5 & 6{,}000\\
Groups primitive over $\CC$ & 76 & 31{,}400\\
Comparison with Cohen's Table II & 19 & 10{,}300\\
Non-conjugacy & 18 & 7{,}700\\
List, models and generating matrices & 9 & 5{,}700\\
\midrule
Total & 150 & 79{,}200\\
\bottomrule
\end{tabular}
\caption{Size of the formalization of Cohen's classification, with
docstrings and comments; $4{,}417$ theorems in all.}
\label{tab:size}
\end{table}

\FloatBarrier
\section{Matrix models}\label{sec:julia}

Since 2023 I have had code for complex reflection groups in OSCAR
\cite{thiel2024complex}. For this project I had the AI
turn it into a standalone package, ReflectionGroups.jl \cite{thiel2026reflectiongroups}, find
explicit matrix models of all symplectic reflection groups, formalize them in Lean, and add them to
the package. So one can now work with any irreducible finite symplectic reflection group in OSCAR.
The default models of the package, for the complex and for the symplectic reflection groups, are
the matrices of the Lean formalizations of the Shephard--Todd and the Cohen classification, and Lean
proves that they generate a group of the given type. Since OSCAR lets matrices act on row vectors,
the package returns their transposes. A quaternionic
group of rank $n$ is returned as a group of $2n\times2n$ matrices over a cyclotomic field, acting on
$\CC^{2n}$; Table~\ref{tab:julia} shows how each type is selected.

\begin{table}[!h]
\centering\small
\renewcommand{\arraystretch}{1.15}
\begin{tabular}{@{}ll@{}}
\toprule
Group & Function call\\
\midrule
$G(m,p,n)$ & \texttt{complex\_reflection\_group(m, p, n)}\\
$G_k$, $4\le k\le37$ & \texttt{complex\_reflection\_group(k)}\\
\midrule
1.\ $G_n(K,H)$ & \texttt{symplectic\_reflection\_group(:mono, n, K, H)}\\
2.\ $G_m(a,b,r)$ & \texttt{symplectic\_reflection\_group(:waldron, m, a, b, r)}\\
3.\ sporadic & \texttt{symplectic\_reflection\_group(:pairs, i)}, $i=0,\dots,5$\\
4.\ $E(H)$ & \texttt{symplectic\_reflection\_group(:E, t, d, tw)}\\
5.\ $H_\HH$ & \texttt{symplectic\_reflection\_group(:complex, c)}\\
6.\ Table II & \texttt{symplectic\_reflection\_group(:S1)}, and so on\\
\bottomrule
\end{tabular}
\caption{Constructing the groups in ReflectionGroups.jl. The quaternion groups $K$, $H$ are given as
\texttt{(:C, m)}, \texttt{(:D, m)}, \texttt{:T}, \texttt{:O}, \texttt{:I}; the sporadic groups are
numbered in the order of Table~\ref{tab:families}; $t=3,4,5$ stands for $A_4,S_4,A_5$, and
\texttt{tw} for $\chi\ne1$; $c$ is a Shephard--Todd type.}
\label{tab:julia}
\end{table}

\FloatBarrier
\printbibliography
\end{document}